\documentclass[12pt,reqno]{amsart}
\usepackage[T1]{fontenc}
\usepackage{lmodern}
\usepackage{float}
\usepackage{amsmath,amssymb}
\usepackage[hidelinks]{hyperref}
\calclayout
\hypersetup{pdftitle={Prescribing the parity of partition numbers}}
\newtheorem{theorem}{Theorem}
\newtheorem{proposition}[theorem]{Proposition}
\newtheorem{lemma}[theorem]{Lemma}
\theoremstyle{remark}
\newtheorem*{remark}{Remark}
\newtheorem*{example}{Example}
\theoremstyle{plain}
\newtheorem*{newmanproblem}{Newman's Problem}

\numberwithin{equation}{section}
\newcommand{\F}{\mathbb F}
\newcommand{\Q}{\mathbb Q}
\newcommand{\Z}{\mathbb Z}
\newcommand{\C}{\mathbb C}
\newcommand{\OO}{\mathcal O}
\newcommand{\A}{\mathfrak a}
\newcommand{\pp}{\mathfrak p}
\newcommand{\mo}{m_{\mathrm{o}}}
\newcommand{\me}{m_{\mathrm{e}}}
\newcommand{\noo}{n_{\mathrm{o}}}
\newcommand{\nee}{n_{\mathrm{e}}}
\DeclareMathOperator{\Cl}{Cl}

\DeclareMathOperator{\ord}{ord}
\newcommand{\artlink}[2]{\href{https://doi.org/#1}{\textit{#2}}}
\hypersetup{pdfauthor={Ken Ono}}
\title{Prescribing the parity of partition numbers}
\author{Ken Ono}
\address{Axiom Math, 124 University Avenue, Palo Alto, CA 94301, USA}
\email{ken@axiommath.ai}
\date{}
\begin{document}
\begin{abstract}
Even and odd values of the partition function \(p(n)\) are conjectured
to occur equally often, like heads and tails in independent tosses of
a fair coin. Choose any infinite set of tosses in advance. The
probability that every one comes up heads is zero. Yet for partition
numbers it is possible to choose the positions in advance and prescribe the
parity. Without computing any partition numbers, we construct two
strictly increasing sequences \((a_i)\) and \((b_i)\) such that every
\(p(a_i)\) is odd and every \(p(b_i)\) is even. This answers a
well-known question dating to Newman in 1960. More precisely, for each positive
square-free \(D \equiv 23 \pmod{24}\), we determine the least positive
\(m\) coprime to \(6\) for which \(p\!\left(\frac{Dm^2+1}{24}\right)\)
is odd and the least for which it is even. When \(D\) is prime, two
polynomial degrees give these multipliers. As \(D\) varies over these
primes, arranging the corresponding indices in increasing order for
each parity gives the two sequences. Using cyclic \(3\)-isogenies between
elliptic curves with complex multiplication, we recover the reduction
modulo \(2\) of the level-six class polynomial in the Lee--Zamorzaev
trace formula from the classical Hilbert class polynomial.
\end{abstract}
\maketitle

\section{Introduction}\label{sec:intro}

The partition function \(p(n)\) counts the partitions of \(n\), that is,
the nonincreasing sequences of positive integers with sum \(n\). We
include the empty partition and set \(p(0):=1\). Ramanujan~\cite{Ramanujan1919,Ramanujan1921}
discovered that the partition numbers satisfy, for every \(n\geq 0\), the congruences
\[
\begin{aligned}
p(5n+4)&\equiv0\pmod{5},\\
 p(7n+5)&\equiv0\pmod{7},\\
 p(11n+6)&\equiv0\pmod{11}.
\end{aligned}
\]
For the prime \(2\), every arithmetic
progression contains infinitely many indices at which \(p(n)\) is even
and infinitely many at which it is odd~\cite{OnoAP,Radu}.

How random is the parity of \(p(n)\)? In 1967 Parkin and
Shanks~\cite[p.~468, (8), and Tables~4 and~7]{ParkinShanks} found
exactly \(200{,}000\) odd values and \(200{,}000\) even values among
\(p(0),\ldots,p(399{,}999)\). They also counted all \(256\) patterns
of eight consecutive parities at two million starting positions.
Their computations suggest that successive parities behave like
independent tosses of a fair coin. For every fixed \(k\ge1\), each
prescribed pattern of \(k\) consecutive parities should occur with
limiting frequency \(2^{-k}\). The familiar conjecture that half
the partition numbers are odd is the case \(k=1\).

Despite the simplicity of these conjectures, little is known. Wang~\cite[Theorem~1.1]{Wang} recently proved that,
for some \(c>0\) and all sufficiently large \(X\), the two counts satisfy
\[
 \#\{0\le n\le X : p(n)\equiv r\pmod{2}\}
 \ge \frac{cX^{3/4}}{\log X\,\log\log X}
 \qquad (r=0,1).
\]
Whether both parities occur with positive lower density remains open.

Kolberg~\cite{Kolberg} proved in 1959 that both parities occur infinitely
often. As Parkin and Shanks~\cite[p.~466]{ParkinShanks} observed, his
proof leaves the indices unidentified. In 1960 Newman~\cite[Theorem~2]{Newman60}
gave another proof of infinitude and later posed the infinitude question
in the \emph{American Mathematical Monthly}~\cite[Problem~4944]{Newman61}.
Citing Newman's 1960 paper, Eriksson~\cite[p.~55]{Eriksson} stated the
constructive problem explicitly.

\begin{newmanproblem}
Exhibit an infinite sequence of integers \(n_1<n_2<\cdots\) for which
every \(p(n_i)\) is odd, and another for which every \(p(n_i)\) is even.
\end{newmanproblem}

Earlier work on Newman's Problem approached it through finite sets of
indices. Eriksson~\cite{Eriksson} and the author~\cite{OnoOdd}
constructed explicit finite sets \(S\) for which the sum
\(\sum_{n\in S}p(n)\) is odd. Each such set therefore contains an
index at which \(p(n)\) is odd. When \(S\) has even cardinality,
it also contains an index at which \(p(n)\) is even. More recently,
Cossaboom and Zhou~\cite{CZ} used Hecke operators to construct
further families of finite sets in which an odd partition value must
occur. These results leave the individual index of prescribed parity
undetermined.

We solve Newman's Problem by constructing the two sequences directly
from Hilbert class polynomials. For
positive square-free integers \(D\equiv23\pmod{24}\), we consider the
quadratic progressions 
\begin{equation}
 N_D(m):=\frac{Dm^2+1}{24},\qquad m\ge1,\quad \gcd(m,6)=1.
\end{equation}
We call such a multiplier \(m\) \emph{admissible}, and we note that \(N_D(m)\) is always an integer.
The author and Swaminathan~\cite[Theorem~1]{OS} proved that both
parities occur infinitely often on each of these progressions. Let
\(\mo(D)\) and \(\me(D)\) denote the least admissible multipliers
for which \(p(N_D(m))\) is odd and even, respectively. For prime \(D\),
we determine both multipliers.

The input is the classical Hilbert class polynomial
\(\mathcal H_{-D}(X)\in\Z[X]\) of discriminant \(-D\) (see \eqref{eq:hilbert}), whose roots are the
\(j\)-invariants of the complex elliptic curves whose endomorphism
rings have discriminant \(-D\). Its degree \(h:=h(-D)\) is the class number
of \(\Q(\sqrt{-D})\). 
These polynomials can be computed using Sutherland's Chinese remainder
algorithm~\cite[Algorithm~2]{Sutherland}. For \(D=23\) and \(47\), we have
\[
\begin{aligned}
\mathcal H_{-23}(X)
 &=X^3+3491750\,X^2-5151296875\,X+12771880859375,\\
\mathcal H_{-47}(X)
 &=X^5+2257834125\,X^4-9987963828125\,X^3
 +5115161850595703125\,X^2\\ &\qquad  \qquad\qquad-14982472850828613281250\,X
 +16042929600623870849609375.
\end{aligned}
\]
Write \(\F_2:=\Z/2\Z\) and put \(C_D(X):=\mathcal H_{-D}(X)\bmod 2\).
For example, we have
\[
\begin{aligned}
C_{23}(X)&=X^3+X+1,\\
C_{47}(X)&=X^5+X^4+X^3+X^2+1.
\end{aligned}
\]
From \(C_D(X)\), we define four polynomials in \(\F_2[X]\) by setting
\begin{equation}\label{eq:algorithm}
\begin{aligned}
 V(X)&:=X^h C_D\!\left(\frac{(X+1)^4}{X}\right),
 &V^\vee(X)&:=X^{4h}V(X^{-1}),\\
 G(X)&:=\gcd\bigl(V(X),V^\vee(X)\bigr),
 &L(X)&:=XG'(X).
\end{aligned}
\end{equation}
Here \(V^\vee(X)\) is the reciprocal of \(V(X)\), the greatest common
divisor is monic, and the prime denotes formal differentiation. Clearly, \(L(X)\) is the sum of the odd-degree terms of \(G(X)\).

Our main theorem expresses the two least multipliers in terms of
polynomial degrees and thereby gives, as \(D\) varies, the two
sequences required by Newman's Problem.

\begin{theorem}\label{thm:main}
For every prime \(D\equiv23\pmod{24}\), the least admissible multipliers
producing odd and even partition numbers are
\begin{equation}\label{eq:first}
   \mo(D)=2h-\deg L,\qquad
   \me(D)=2h+1-\deg\bigl((X+1)L(X)+G(X)\bigr).
\end{equation}
\end{theorem}

\begin{example} We illustrate Theorem~\ref{thm:main} for $D=23$ and $D=47.$ Table~1 below gives the first three values of their quadratic progressions.

\leavevmode\par\nobreak
\begin{table}[H]
\centering
\caption{Partition values at \(m=1,5,7\) for \(D=23\) and \(D=47\).}
\label{tab:opening}
\begin{tabular}{|r|r|r|r|r|}
\hline
\(m\)&\(N_{23}(m)\)&\(p(N_{23}(m))\)&\(N_{47}(m)\)&\(p(N_{47}(m))\)\\
\hline
1&1&1&2&2\\
5&24&\(1\,575\)&49&\(173\,525\)\\
7&47&\(124\,754\)&96&\(118\,114\,304\)\\
\hline
\end{tabular}
\end{table}

\noindent\emph{The case \(D=23\).} The reduction \(C_{23}(X)=X^3+X+1\) has degree
\(h=3\). Write \(A=(X+1)^4=X^4+1\) in \(\F_2[X]\). Substitution in~\eqref{eq:algorithm} gives
\[
\begin{aligned}
 &V(X)=A^3+X^2A+X^3=X^{12}+X^8+X^6+X^4+X^3+X^2+1,\\
 &V^\vee(X)=X^{12}+X^{10}+X^9+X^8+X^6+X^4+1,\\
 &G(X)=\gcd(V,V^\vee)=X^6+X^5+X^4+X^3+X^2+X+1,\\
 &L(X)=XG'(X)=X^5+X^3+X.
\end{aligned}
\]
Since \((X+1)L(X)+G(X)=1\), formula~\eqref{eq:first} gives
\(\mo(23)=6-5=1\) and \(\me(23)=7-0=7\). The first odd value occurs at
\(N_{23}(1)=1\) and the first even value at \(N_{23}(7)=47\).

\smallskip
\noindent\emph{The case \(D=47\).} Here \(C_{47}(X)=X^5+X^4+X^3+X^2+1\) has degree
\(h=5\). The same substitution gives
\[
\begin{aligned}
 &V(X)=A^5+XA^4+X^2A^3+X^3A^2+X^5\\
     &\ \ \ \ \ \ \ =X^{20}+X^{17}+X^{16}+X^{14}+X^{11}+X^{10}+X^6+X^5+X^4+X^3+X^2+X+1,\\
 &V^\vee(X)=X^{20}+X^{19}+X^{18}+X^{17}+X^{16}+X^{15}+X^{14}+X^{10}+X^9+X^6+X^4+X^3+1,\\
&G(X)=X^{10}+X^6+X^5+X^4+1,\\
 &L(X)=X^5.
\end{aligned}
\]
Now \((X+1)L(X)+G(X)=X^{10}+X^4+1\), so \(\mo(47)=10-5=5\) and
\(\me(47)=11-10=1\). The first odd value occurs at \(N_{47}(5)=49\) and
the first even value at \(N_{47}(1)=2\).
\end{example}

\begin{remark}
The proof gives \(\mo(D)\le h\) and
\(\me(D)\le2h+1<D\). The upper bound for \(\mo(D)\) is attained at
\(D=47\), and that for \(\me(D)\) at \(D=23\). Define the corresponding
partition indices by
\[
 \noo(D):=N_D(\mo(D))\qquad  {\text {\rm and}} \qquad\nee(D):=N_D(\me(D)).
\]
As \(D\equiv 23\pmod{24}\) ranges over primes, arranging
the \(\noo(D)\) (resp. \(\nee(D)\)) in increasing order gives \((a_i)\) (resp. \((b_i)\)). Their first terms are given by
\[
\begin{aligned}
 (a_i)_{i\ge1}&=(1,\ 3,\ 7,\ 13,\ 16,\ 18,\ 20,\ 35,\ldots)
     &&\bigl(p(a_i)\ \text{odd}\bigr),\\
 (b_i)_{i\ge1}&=(2,\ 8,\ 10,\ 11,\ 15,\ 21,\ 25,\ 27,\ldots)
     &&\bigl(p(b_i)\ \text{even}\bigr).
\end{aligned}
\]
\end{remark}

To prove these results, we use a connection between partition parity
and traces of singular moduli. As students in the author's 2010 REU, Lee and Zamorzaev~\cite[Theorems~1.2 and~3.3]{LZ}
proved two trace identities that express partition parity in terms of
a class polynomial of level six. They used these identities to compute
the parity at a given index~\cite[Theorem~4.1]{LZ}. In Section~\ref{sec:geometry}, we use
cyclic \(3\)-isogenies to recover the reduction of this polynomial
modulo \(2\) from the classical Hilbert class polynomial.
In Section~\ref{sec:series}, we express two Lambert series in a common
modular coordinate. The first encodes the odd partition values.
To isolate the even values, we add to the first series a sum of
dilations of the second, indexed by the divisors of \(D\).
In Section~\ref{sec:proof}, we determine the least multiplier for
each parity from the first nonzero term of the corresponding series
and illustrate the construction with examples.

\section*{Acknowledgements} \noindent The author thanks George Andrews, Dean Cureton, Jesse Thorner, and Ashvin Swaminathan for comments on earlier drafts of this paper.

\section{Class polynomials and cyclic 3-isogenies}\label{sec:geometry}

Fix a positive square-free integer \(D\equiv23\pmod{24}\). Our goal in
this section is to recover the reduction modulo \(2\) of the level-six
class polynomial that appears in the partition identities of
Section~\ref{sec:series}. We will show that the roots of \(G(X)\)
in~\eqref{eq:algorithm} parametrize, up to isomorphism, the cyclic
\(3\)-isogenies over \(\overline{\F}_2\) whose source and target
\(j\)-invariants are roots of \(C_D(X)\). We will then recover the
desired polynomial by pairing each isogeny with its dual
(Proposition~\ref{prop:comparison}).

For \(z\) in the upper half-plane, put \(q:=e^{2\pi iz}\)
and \(E_z:=\C/(\Z+\Z z)\). Write \(\sigma_3(n):=\sum_{d\mid n}d^3\).
The normalized Eisenstein series of weight four and the modular
discriminant are given by
\begin{equation}\label{eq:level-one-forms}
 E_4(z):=1+240\sum_{n\ge1}\sigma_3(n)q^n,\qquad
 \Delta(z):=q\prod_{n\ge1}(1-q^n)^{24}.
\end{equation}
We normalize \(j\) by the formula
\begin{equation}\label{eq:j-expansion}
 j(z):=\frac{E_4(z)^3}{\Delta(z)}
       =q^{-1}+744+196884q+O(q^2).
\end{equation}
Thus \(j(z)\) is the \(j\)-invariant of the elliptic curve \(E_z\). Over an algebraically closed field, the
\(j\)-invariant determines an elliptic curve up to isomorphism.

Let \(K:=\Q(\sqrt{-D})\) and write \(\OO:=\OO_K\) for its ring of
integers. Since \(-D\equiv 1 \pmod 4\),
it is the fundamental discriminant of \(K\). Its class number \(h=h(-D)\) is the order of
\(\Cl(\OO)\), the group of nonzero fractional ideals modulo principal
fractional ideals. Fix a complex embedding of \(K\). For a fractional
ideal \(\A\), the lattice \(\A\subset\C\) gives an elliptic curve
\(E_{\A}:=\C/\A\) with endomorphism ring \(\OO\). Such an elliptic
curve has \emph{complex multiplication} (CM) by \(\OO\). Distinct
ideal classes give nonisomorphic curves. Their \(j\)-invariants, the
{\it singular moduli} of discriminant \(-D\), define the Hilbert class polynomial
\begin{equation}\label{eq:hilbert}
 \mathcal H_{-D}(X):=\prod_{[\A]\in\Cl(\OO)}
       \bigl(X-j(E_{\A})\bigr).
\end{equation}
The main theorem of complex multiplication implies that
\(\mathcal H_{-D}(X)\) has integer coefficients and is irreducible
over \(\Q\) \cite[Ch.~3]{Cox}. 

\subsection{\texorpdfstring{Two \(j\)-maps on \(X_0(3)\)}
                           {Two j-maps on X0(3)}}

Over an algebraically closed field of characteristic different from \(3\),
a noncuspidal point \(P\) of \(X_0(3)\) represents, up to isomorphism,
a cyclic \(3\)-isogeny \(E\to E/C\), where \(C\) is a subgroup of the
elliptic curve \(E\) of order \(3\). The source and target \(j\)-maps
send \(P\) to \(j(E)\) and \(j(E/C)\), respectively. In the coordinate
\(t\) introduced below, we shall prove in characteristic \(2\) that
\[
  V(t(P))=0 \iff C_D(j(E/C))=0,
  \qquad
  V^\vee(t(P))=0 \iff C_D(j(E))=0.
\]
Therefore, the roots of \(G(X)\) in Theorem~\ref{thm:main} are precisely
the \(t\)-coordinates of the points for which both \(j\)-invariants
are roots of \(C_D(X)\).

Write \(\eta(z):=q^{1/24}\prod_{n\ge1}(1-q^n)\) for Dedekind's
eta function. On \(X_0(3)\) we use the Hauptmodul
\[
  t(z):=\left(\frac{\eta(z)}{\eta(3z)}\right)^{12}
       =q^{-1}-12+54q+O(q^2).
\]
It generates the function field \(\Q(X_0(3))\) and has a simple zero
at the cusp \(0\) and a simple pole at \(\infty\). In this coordinate,
the Fricke involution, which sends a cyclic \(3\)-isogeny to its dual,
acts by \(t\mapsto729/t\). For the subgroup \(C\subset E_z\) generated
by \(1/3\), multiplication by \(3\) identifies \(E_z/C\) with \(E_{3z}\).
Elkies \cite[\S3, (26)--(27)]{Elkies}
proved that
\begin{equation}\label{eq:charzero}
 j(z)=\frac{(t+27)(t+243)^3}{t^3}\qquad {\text {\rm and}}\qquad
 j(3z)=\frac{(t+27)(t+3)^3}{t}.
\end{equation}
Reducing modulo \(2\) gives the
rational functions
\begin{equation}\label{eq:char2}
 j_1(t):=\frac{(t+1)^4}{t^3}\qquad {\text {\rm and}} \qquad
 j_2(t):=\frac{(t+1)^4}{t}.
\end{equation}
The Fricke involution sends \(t\) to \(t^{-1}\), so
\(x(t):=t+t^{-1}\) has the same value on an isogeny and its dual.

The source map in~\eqref{eq:charzero} retains degree \(4\) modulo
\(2\), since its reduced numerator \((t+1)^4\) and denominator \(t^3\)
are coprime. It therefore extends to a finite morphism of projective
lines over \(\Z_{(2)}\). The projective \(t\)-line is normal with
function field \(\Q(t)=\Q(X_0(3))\), so it is the normalization of
the projective \(j\)-line in that field. This normalization is the
coarse modular curve \(X_0(3)\) over \(\Z_{(2)}\), and formation of
the coarse space commutes with reduction modulo \(2\)
\cite[Propositions~6.3(c) and~6.4(b)]{Cesnavicius}. Therefore, \(j_1(t)\)
in~\eqref{eq:char2} gives the source \(j\)-invariant in characteristic
\(2\). Composing with the Fricke involution gives the target
\(j\)-invariant \(j_2(t)=j_1(t^{-1})\).

For an ordinary elliptic curve \(E/\overline{\F}_2\), we have
\(j(E)\ne0\) and \(\operatorname{Aut}(E)=\{\pm1\}\). The four cyclic
subgroups of order \(3\) are the four lines in \(E[3]\simeq\F_3^2\).
Both automorphisms preserve each line, so these subgroups give four
distinct points of \(X_0(3)\) above \(j(E)\).

\subsection{From level six to level three}

The two degeneracy maps \(X_0(6)\to X_0(3)\) attach two cyclic
\(3\)-isogenies to a level-six CM point. We shall relate their
\(x\)-values after reduction at \(2\) to the level-six Hauptmodul
\(J\) defined below. In characteristic zero, write a
noncuspidal point of \(X_0(6)\) as \((E,C)\), where \(C\subset E\)
is cyclic of order \(6\). Let \(C_\ell\) be its subgroup of order
\(\ell\) for \(\ell=2,3\), and let
\(\pi:E\to E/C_2\) be the quotient. The two maps send \((E,C)\) to
\[
 (E,C_3)\qquad\text{and}\qquad (E/C_2,\pi(C_3)),
\]
respectively. The corresponding pullbacks of \(t\) are
\(t_1(z):=t(z)\) and \(t_2(z):=t(2z)\). 

The Atkin--Lehner involution \(w_\ell\) replaces the
degree \(\ell\) isogeny by its dual and transports the subgroup at the
other prime. In particular, \(w_2\) interchanges \(t_1\) and \(t_2\).
Following Zagier~\cite[\S8]{Zagier} and Lee and
Zamorzaev~\cite[\S1]{LZ}, we let
\begin{equation}\label{eq:U}
 U:=\left(\frac{\eta(z)\eta(2z)}{\eta(3z)\eta(6z)}\right)^4
 \qquad {\text {\rm and}}  \qquad J:=U+4+\frac{81}{U}.
\end{equation}
Here \(J\) is the Hauptmodul on \(X_0(6)/\langle w_2,w_3\rangle\)
normalized by \(J=q^{-1}+O(q)\) at \(\infty\).
For CM values, fix an embedding \(\overline{\Q}\hookrightarrow
\overline{\Q}_2\) and write \(\bar u\) for the reduction of a
\(2\)-integral value \(u\) in \(\overline{\F}_2\). We reduce
polynomials coefficientwise.

\begin{lemma}\label{lem:degeneracy}
The two pullbacks satisfy
\begin{equation}\label{eq:symmetric}
 t_1t_2=U^3\qquad {\text {\rm and}}\qquad t_1+t_2=U^2+9U.
\end{equation}
At a CM point where both \(t_i\) are units at \(2\), \(U\) is also
a unit. Counting multiplicities, we have
\begin{equation}\label{eq:pair}
 \{x(\bar t_1),x(\bar t_2)\}=\{\bar J,\bar J^{\,2}\}.
\end{equation}
\end{lemma}
\begin{proof}
The eta products give \(t_1t_2=U^3\). The eta-quotient
criterion~\cite[Theorem~1.64]{OnoWeb} applies with weight zero and
congruence sums \(-24\) and \(24\). The character of \(U\) is trivial
since \(3^{-8}\) is a square, and the rational Fourier coefficients
give \(U\in\Q(X_0(6))\). Since \(w_2\) fixes \(U^3\),
the ratio \((U\circ w_2)/U\) is a cube root of unity in the constant
field \(\Q\). Thus \(w_2\) fixes \(U\).

Only the cusps \(\infty\) and \(1/3\) lie over the pole of \(t\)
under the first degeneracy map, and \(w_2\) exchanges them. Hence
\(t_1,t_2\) and \(U\) can have poles only at these two cusps. At
\(\infty\) the eta products give
\[
 t_1=q^{-1}-12+O(q),\quad t_2=q^{-2}-12+O(q^2),\quad
 U=q^{-1}-4-2q+O(q^2).
\]
Therefore, \(t_1+t_2-U^2-9U\) vanishes at \(\infty\) and, by
\(w_2\)-invariance, at \(1/3\). It is regular on the complete
curve and therefore vanishes identically (see also
Maier~\cite[Table~6]{Maier}).

If the \(t_i\) are units at \(2\), so is \(U\) by the product
identity. Reducing both identities gives
\[
 (X-\bar t_1)(X-\bar t_2)=(X-\bar U)(X-\bar U^2).
\]
Now apply \(x\) to each root. By~\eqref{eq:U},
\(x(\bar U)=\bar J\), and \(x(\bar U^2)=\bar J^{\,2}\).
\end{proof}

\subsection{Recovering the level-six class polynomial}

We apply Lemma~\ref{lem:degeneracy} at one CM point for each ideal
class of \(\OO\). The resulting identities express the reduction of
the level-six class polynomial in terms of level-three CM values.
We then recover this polynomial from \(G(X)\)
by pairing each cyclic \(3\)-isogeny between reduced CM curves with
its dual.

Since \(-D\equiv1\pmod{24}\), both \(2\) and \(3\) split in \(\OO\).
For \(\ell=2,3\), choose a prime \(\pp_\ell\) above \(\ell\), with
conjugate \(\bar{\pp}_\ell\). The subgroup of \(E_\A\) annihilated by
\(\pp_\ell\) is \(E_\A[\pp_\ell]=\pp_\ell^{-1}\A/\A\). For
\(P_\A:=(E_\A,E_\A[\pp_2],E_\A[\pp_3])\), put
\begin{equation}\label{eq:level6}
 H_D^*(X):=\prod_{[\A]\in\Cl(\OO)}\bigl(X-J(P_\A)\bigr).
\end{equation}
These points represent the Atkin--Lehner orbits used by Lee and
Zamorzaev. To see the level condition, write
\(\tau:=(-b+\sqrt{-D})/(2a)\) for the CM point of a primitive
positive definite form \([a,b,c]\) of discriminant \(-D\).
Since \(\OO=\Z+\Z a\tau\), the subgroup generated by \(1/6\)
in \(E_\tau\) is \(\OO\)-stable precisely when \(6\mid a\),
the condition defining their level-six forms. The two \(\OO\)-stable lines in
\(E_\A[\ell]\) are the eigenspaces for
\(\OO/\ell\OO\simeq\F_\ell\times\F_\ell\). Quotienting by
\(E_\A[\pp_\ell]\) replaces \(\A\) by \(\pp_\ell^{-1}\A\), and
the dual kernel is annihilated by \(\bar{\pp}_\ell\). Therefore,
\(w_\ell\) swaps the two choices at \(\ell\) and preserves the
choice at the other prime. Since isomorphisms of CM lattices preserve
these choices, it follows that each orbit has exactly one representative with
the chosen pair of primes~\cite[\S8]{Zagier}. Only the identity in
the Atkin--Lehner group preserves both choices, and
\(\OO^\times=\{\pm1\}\), so every projective stabilizer is trivial
and each weight is one. Thus~\eqref{eq:level6} is the
level-six class polynomial of Lee and Zamorzaev, who show that
its coefficients are integers~\cite[(18) and the following remark]{LZ}.

Set \(s_\A:=t(E_\A,E_\A[\pp_3])\). By~\eqref{eq:charzero}, \(s_\A\)
is a root of the monic polynomial
\[(X+27)(X+243)^3-j(E_\A)X^3.\]
Its coefficients are algebraic integers
and its constant term \(3^{18}\) is a unit at \(2\). Therefore, \(s_\A\)
is a unit at \(2\). With \(g_\A:=\bar s_\A\), define
\[
 P_D(X):=\prod_{[\A]\in\Cl(\OO)}\bigl(X-x(g_\A)\bigr).
\]

\begin{proposition}\label{prop:comparison}
The polynomial \(P_D(X)\) equals \(\overline{H_D^*}(X)\) and belongs
to \(\F_2[X]\). Moreover, \(G(X)\) is square-free and reciprocal of
degree \(2h\), satisfies \(G(0)=G(1)=1\), and is given by
\begin{equation}\label{eq:edge}
 G(X)=X^hP_D(X+X^{-1}).
\end{equation}
\end{proposition}
\begin{proof}
At \(P_\A\) the two degeneracy maps give \(t\)-coordinates \(s_\A\)
and \(s_{\pp_2^{-1}\A}\). Write \(x_\A:=x(g_\A)\) and
\(y_\A:=\overline{J(P_\A)}\). Taking the product of the monic
quadratics given by~\eqref{eq:pair} over all ideal classes gives
\[
 \prod_{[\A]}(X-x_\A)(X-x_{\pp_2^{-1}\A})
   =\prod_{[\A]}(X-y_\A)(X-y_\A^2).
\]
Multiplication by \([\pp_2^{-1}]\) permutes the ideal classes.
Frobenius permutes the \(y_\A\) with multiplicities, since
\(\overline{H_D^*}\) has coefficients in \(\F_2\). The two sides
are therefore \(P_D(X)^2\) and \(\overline{H_D^*}(X)^2\).
Injectivity of squaring gives the asserted equality.

We next identify the roots of \(C_D(X)\). The curves \(E_\A\) have
potentially good reduction since their \(j\)-invariants are integral.
Their reductions are ordinary by Deuring's criterion, since \(2\)
splits in \(K\)~\cite[\S3.1]{OS}. Specialization embeds \(\OO\)
in each geometric endomorphism ring. The endomorphism algebra of an
ordinary elliptic curve over \(\overline{\F}_2\) is imaginary
quadratic, so it equals \(K\) under this embedding. Maximality of
\(\OO\) now gives equality of the rings.

To see that the reductions are distinct, pass to a common base of
good reduction over which the CM endomorphisms are defined. The
idempotents in \(\OO\otimes\Z_2\simeq\Z_2\times\Z_2\) split the
connected--\'etale sequence of each \(2\)-divisible group.
By Serre--Tate theory each \(E_\A\) is therefore the canonical lift
of its reduction~\cite[Theorems~1.2.1 and~2.1]{Katz}. Isomorphic
geometric reductions would give isomorphic lifts, hence the same
ideal class~\cite[\S3.3]{OS}. Therefore, \(C_D(X)\) has \(h\) distinct
roots, all nonzero by ordinarity.

By~\eqref{eq:algorithm} and~\eqref{eq:char2}, the target and source
conditions are given by \(V(X)=X^hC_D(j_2(X))\) and
\(V^\vee(X)=X^{3h}C_D(j_1(X))\), respectively. Both have constant
term one, and \(X=1\) gives the supersingular invariant \(j=0\).
At every other nonzero finite value, the derivatives
\[j_1'(X)=(X+1)^4/X^4 \qquad{\text {\rm and}} \qquad j_2'(X)=(X+1)^4/X^2\]
are nonzero.
Since \(C_D\) is separable, the common roots are simple, and they
parametrize the cyclic \(3\)-isogenies between the reduced CM curves.

There are exactly two such isogenies from each source. The kernels
associated to \(\pp_3\) and \(\bar{\pp}_3\) remain distinct under
reduction, since \(3\) is invertible, and their targets belong to
the CM set by ideal multiplication. Conversely, any isogeny
\(f:E\to E'\) of degree \(3\) between curves in the set identifies
their endomorphism algebras by conjugation, with \(f^{-1}=f^\vee/3\).
It identifies their endomorphism rings as well, since both are
maximal orders. Therefore, \(\ker f\) is \(\OO\)-stable and is one of
the two eigenlines in \(E[3]\). The two kernels give distinct points
of \(X_0(3)\), as the only automorphisms of the source are \(\pm1\).

The \(\pp_3\)-isogenies have coordinates \(g_\A\), and their duals
have coordinates \(g_\A^{-1}\). Pairing the \(2h\) simple roots gives
\[
 G(X)=\prod_{[\A]}(X-g_\A)(X-g_\A^{-1})
     =X^h\prod_{[\A]}\bigl(X+X^{-1}-x(g_\A)\bigr).
\]
This proves~\eqref{eq:edge} and reciprocity. Neither \(0\) nor \(1\)
is a root, so \(G(0)=G(1)=1\) in \(\F_2\).
\end{proof}

\section{The two Lambert series}\label{sec:series}

Keep \(D\) as in Section~\ref{sec:geometry}. The first of our two
Lambert series records the odd values of \(p(N_D(m))\). A divisor
sum of dilations of the second will isolate the even values.

For admissible \(m\), let \(b(m)\in\F_2\) be the reduction of
\(p(N_D(m))\) modulo \(2\), and put \(b(m):=0\) otherwise. For \(c:\Z_{>0}\to\F_2\), define
\begin{equation}\label{eq:Lamop}
 \mathcal L_D(c):=\sum_{m\ge1}c(m)
       \sum_{\substack{v\ge1\\(v,D)=1}}q^{mv},
 \qquad F_D:=\mathcal L_D(b).
\end{equation}
Write \(\ord_q\) for the least exponent with nonzero coefficient in
a nonzero Laurent series. If \(r\) is the first index with \(c(r)=1\),
then \(\ord_q\mathcal L_D(c)=r\), since only \(m=r\) and \(v=1\)
contribute to the first nonzero term.

\subsection{The trace series}

The trace identities of Lee and Zamorzaev express \(F_D\) in terms
of \(H_D^*(X)\). Proposition~\ref{prop:comparison} lets us replace
this level-six polynomial by \(G(X)\) and write \(F_D\) as a
logarithmic derivative in the level-three coordinate \(t\). In
identities over \(\F_2\), \(t\) denotes its reduced \(q\)-expansion.

\begin{lemma}\label{lem:lambert}
In \(\F_2[[q]]\), the series \(F_D\) satisfies
\begin{equation}\label{eq:log}
 F_D=h+\frac{x(t)P_D'(x(t))}{P_D(x(t))}
     =\frac{tG'(t)}{G(t)},
\end{equation}
where \(h\) is viewed in \(\F_2\).
\end{lemma}
\begin{proof}
For \(r\ge1\), let \(J_r(X)\in\Z[X]\) be the monic polynomial of degree \(r\)
characterized by \(J_r(J(z))=q^{-r}+O(q)\), and put \(J_0(X):=1\). These Faber
polynomials are obtained by subtracting lower powers of \(J\) from
\(J(z)^r\) to cancel the terms from \(q^{1-r}\) through the constant
term. With
\(\Theta:=q\,d/dq\), define the traces
\[
 A_r:=\sum_{[\A]\in\Cl(\OO)}J_r(J(P_\A)).
\]
For the fundamental discriminant \(-D\), Lee and
Zamorzaev~\cite[Theorems~1.2 and~3.3]{LZ} give the identities
\begin{align}
 A_r&\equiv\sum_{\substack{m\mid r\\(m,6)=1\\(r/m,D)=1}}
       p(N_D(m))\pmod 2\qquad(r\ge1),\label{eq:LZtrace}\\
 \sum_{r\ge0}A_rq^r
   &=-\frac{\Theta\bigl(H_D^*(J(z))\bigr)}
            {H_D^*(J(z))}.\label{eq:LZlog}
\end{align}
The sum in~\eqref{eq:LZtrace} gives the coefficient of \(q^r\) in
\(F_D\). Since \(A_0=h\), the series on the left
of~\eqref{eq:LZlog} reduces to \(h+F_D\).

If we let
\(R(q):=\prod_{n\ge1}(1-q^n)/(1-q^{3n})\), then we have
\(t=q^{-1}R(q)^{12}\) and \(U=q^{-1}R(q)^4R(q^2)^4\).
Since \(R(q^2)\equiv R(q)^2\pmod2\), \(U\) reduces to \(t\)
and \(J\) to \(x(t)\). The derivative of \(R(q)^{12}\) vanishes
in characteristic \(2\), so \(\Theta t=t\) and \(\Theta x(t)=x(t)\).
Proposition~\ref{prop:comparison} and the chain rule now give
\[
 h+F_D=\frac{x(t)P_D'(x(t))}{P_D(x(t))}.
\]
Taking the logarithmic derivative of \(G(t)=t^hP_D(x(t))\) gives
\(tG'(t)/G(t)=h+(h+F_D)=F_D\).
\end{proof}

\subsection{The series of admissible multipliers}

To isolate the even partition values, we need the contribution of
every admissible \(m\). A divisor sum in Section~\ref{sec:proof}
will impose the condition \((v,D)=1\). Here we allow all \(v\ge1\)
and compute the series
\[
 E(q):=\sum_{\substack{m\ge1\\(m,6)=1}}\ \sum_{v\ge1}q^{mv}
 \quad\text{in }\F_2[[q]].
\]

\begin{lemma}\label{lem:even}
In \(\F_2[[q]]\), we have \(E(q)=1/(1+t)\).
\end{lemma}

\begin{proof}
Write \(n=2^i3^jw\) with \((w,6)=1\). The coefficient of \(q^n\)
in \(E(q)\) is the number of divisors of \(w\) modulo \(2\), so it
is \(1\) precisely when \(w\) is a square. Doubling \(n\) preserves
this coefficient. Since \(E(q)^2=E(q^2)\) in \(\F_2[[q]]\), the
even powers cancel in \(E(q)^2+E(q)\). The remaining exponents are
the odd squares and three times the odd squares, according as \(j\)
is even or odd. We therefore obtain
\begin{equation}\label{eq:AS}
 E(q)^2+E(q)
 =\sum_{\substack{r\ge1\\r\ \mathrm{odd}}}
   \bigl(q^{r^2}+q^{3r^2}\bigr).
\end{equation}

Differentiating Jacobi's triple product~\cite[Theorem~2.8, (2.2.10)]{Andrews}
and using \((1-q^n)^8\equiv1-q^{8n}\pmod2\), we obtain
\[
 \sum_{\substack{r\ge1\\r\ \mathrm{odd}}}q^{r^2}
 \equiv q\prod_{n\ge1}(1-q^{8n})^3
 \equiv \Delta(z)\pmod2.
\]
Since \(E_4\equiv1\pmod2\), equation~\eqref{eq:j-expansion} identifies
the two theta series in~\eqref{eq:AS} with the reductions of \(1/j(z)\)
and \(1/j(3z)\), respectively. Substituting the formulas
in~\eqref{eq:char2} gives
\[
 E(q)^2+E(q)
 =\frac{1}{j_1(t)}+\frac{1}{j_2(t)}
 =\frac{t^3+t}{(t+1)^4}
 =\frac{t}{(t+1)^2}.
\]
The two roots of this quadratic are \(1/(1+t)\) and \(t/(1+t)\).
Since \(t\) has a simple pole at the cusp \(\infty\), their constant
terms are \(0\) and \(1\), respectively. The defining series for
\(E(q)\) has zero constant term, so \(E(q)=1/(1+t)\).
\end{proof}

\section{First occurrences and examples}\label{sec:proof}

The order of \(F_D\) gives the first odd multiplier. For the first
even multiplier, we add a divisor sum of dilations of \(E\) that
accounts for all admissible \(m\). Combining the term \(d=1\) with
\(F_D\) gives a rational function of \(t\). We shall show that for
prime \(D\) its leading term survives, giving the second degree formula
in Theorem~\ref{thm:main}.

\begin{theorem}\label{thm:squarefree}
Let \(D\equiv23\pmod{24}\) be positive and square-free, and let \(\ell\)
be its least prime factor. For \(G(X)\) and \(L(X)\) as
in~\eqref{eq:algorithm}, put
\[
 r:=2h+1-\deg\bigl((X+1)L(X)+G(X)\bigr).
\]
Then we have
\[
 \mo(D)=2h-\deg L\le h\qquad {\text {\rm and}} \qquad
 \me(D)=\ord_q\left(\frac{L(t)}{G(t)}+\sum_{d\mid D}E(q^d)\right).
\]
If \(r\ne\ell\), then \(\me(D)=\min(r,\ell)\). If \(r=\ell\), then
\(\me(D)>\ell\).
\end{theorem}

\begin{proof}[Proof of Theorems~\ref{thm:main} and~\ref{thm:squarefree}]
Since \(t\) has a simple pole at \(\infty\), nonzero polynomials
\(A(X),B(X)\in\F_2[X]\) satisfy
\begin{equation}\label{eq:degreeorder}
 \ord_q\frac{A(t)}{B(t)}=\deg B-\deg A.
\end{equation}
\smallskip

\noindent
{\bf The odd values.} The square-free polynomial \(G(X)\) has
positive degree, so \(G'\ne0\). By Lemma~\ref{lem:lambert},
\(F_D=L(t)/G(t)\). By~\eqref{eq:Lamop}
and~\eqref{eq:degreeorder}, we have
\(\mo(D)=\ord_q F_D=2h-\deg L\). By reciprocity, if \(i\) is an
odd exponent occurring in \(G(X)\), so is \(2h-i\). At least one
is \(\ge h\), which gives \(\deg L\ge h\) and \(\mo(D)\le h\).
\smallskip

\noindent
{\bf The even values.} Let \(a\) be the indicator function of the admissible
multipliers. Over \(\F_2\), \(a+b\) indicates those admissible \(m\)
for which \(p(N_D(m))\) is even. To impose \((v,D)=1\) in the series
for \(a\), we use the divisor sum of~\cite[(3.8)]{OnoParity}
and~\cite[(4.3)--(4.4)]{OS}. For a fixed admissible \(m\), the term
\(q^{mv}\) occurs in the inner sum of \(E(q^d)\) precisely when
\(d\mid v\), with inner index \(v/d\). Summing over \(d\mid D\)
counts the divisors of \(\gcd(v,D)\). Since \(D\) is square-free,
this count is odd precisely when \((v,D)=1\).  Therefore, we have
\[
 \mathcal L_D(a+b)=F_D+\sum_{d\mid D}E(q^d).
\]
An even value exists by~\cite[Theorem~1]{OS}, so the order of this
series is \(\me(D)\).

Separate the term \(d=1\). By Lemmas~\ref{lem:lambert}
and~\ref{lem:even}, we have
\begin{equation}\label{eq:evenratio}
 F_D+E(q)=\frac{(t+1)L(t)+G(t)}{(t+1)G(t)}.
\end{equation}
The numerator polynomial has degree at most \(2h\) and value
\(G(1)=1\) at \(X=1\). By~\eqref{eq:degreeorder}, the quotient has
order \(r\), with \(1\le r\le2h+1\). Among the remaining terms,
only \(E(q^\ell)\) contributes at \(q^\ell\), and none contributes
earlier. Therefore, the order is \(\min(r,\ell)\) if \(r\ne\ell\).
If \(r=\ell\), the two leading terms cancel. In that case the
author and Swaminathan~\cite[Theorem~1, (1.2)]{OS} give the bound
\[
 \me(D)\le(12h+2)\prod_{p\mid D}(p+1).
\]
Expanding~\eqref{eq:evenratio} and the remaining divisor terms
through this exponent determines \(\me(D)\).
\smallskip

\noindent
{\bf Prime discriminants.} For prime \(D\) it suffices to show
that \(2h+1<D=\ell\). Every ideal class has a reduced representative
\([a,b,c]\) with \(4ac-b^2=D\) and \(|b|\le a\le c\)
\cite[Theorems~2.8 and~7.7(ii)]{Cox}. Therefore, we have \(a\le\sqrt{D/3}\),
and for each \(a\) there are at most \(a+1\) odd choices of \(b\),
each determining \(c\). With \(M:=\lfloor\sqrt{D/3}\rfloor\), we get
\[
 2h+1\le 2\sum_{a=1}^M(a+1)+1=M(M+3)+1
       \le D/3+\sqrt{3D}+1<D
\]
for \(D\ge23\). This proves \(\me(D)=r\) and hence
Theorem~\ref{thm:main}. Finally, \(D\) is the square-free part of
\(24N_D(m)-1=Dm^2\), so different \(D\) yield different indices.
Dirichlet's theorem gives infinitely many primes \(D\equiv23\pmod{24}\),
so both sequences are infinite.
\end{proof}

\begin{remark}
The primes need not give the indices in increasing order. For
example, \(D=47\) gives \(\noo(47)=49\), whereas \(D=71\) gives
\(\noo(71)=3\). To enumerate either sequence through \(B\), it
suffices to take primes \(D\equiv23\pmod{24}\) with \(D\le24B-1\), retain the indices at most
\(B\), and sort them. Indeed, \(D\le Dm^2=24N_D(m)-1\).
To obtain increasing indices directly, take \(D_1:=23\) and let
\(D_{i+1}\) be the least prime congruent to \(23\) modulo \(24\)
that exceeds \(D_i^3\). Both least multipliers at \(D_i\) satisfy
\(m<D_i\), so for either one and every admissible \(m'\) we have
\[
 24N_{D_i}(m)-1<D_i^3<D_{i+1}\le24N_{D_{i+1}}(m')-1.
\]
This gives two increasing subsequences, each with \(O(\log\log B)\)
terms up to \(B\), since \(D_i\ge23^{3^{i-1}}\).
\end{remark}

\subsection{Examples}\label{sub:examples}

The bounds for prime \(D\) are sharp. The example \(D=23\) attains
the bound for the first even value, and \(D=47\) attains the bound
for the first odd value. The composite example \(D=95\) shows how
the divisor sum changes the first even multiplier when \(r=\ell\).

For \(D=23\), substituting \(C_{23}(X)=X^3+X+1\)
into~\eqref{eq:algorithm} gives
\[
 G(X)=1+X+X^2+X^3+X^4+X^5+X^6,\qquad L(X)=X+X^3+X^5.
\]
Thus \((X+1)L(X)+G(X)=1\), giving \(\mo(23)=1\) and
\(\me(23)=7=2h+1\) at the indices \(1\) and \(47\) in
Table~\ref{tab:opening}. This example also checks the class polynomial
comparison directly. Lee and Zamorzaev~\cite[remark following (18)]{LZ}
give \(H_{23}^*(X)=X^3+13X^2-274X-4265\). Its reduction is
\(P_{23}(X)=X^3+X^2+1\), and \(X^3P_{23}(X+X^{-1})\) gives
the same \(G(X)\).

For \(D=47\), the polynomial \(C_{47}(X)\) in the introduction gives
\[
 G(X)=X^{10}+X^6+X^5+X^4+1,\qquad L(X)=X^5.
\]
Now \((X+1)L(X)+G(X)=X^{10}+X^4+1\), so \(\mo(47)=5=h\)
and \(\me(47)=1\), at indices \(49\) and \(2\), respectively.
Table~\ref{tab:examples} also illustrates the role of the coefficients
of the Hilbert class polynomial. The last two primes have the same
class number, but the partition values at \(m=1\) have opposite
parities, and the other parity first occurs at \(m=11\) and \(13\),
respectively.

\begin{table}[htbp]
\caption{Multipliers and indices of the first odd and even partition numbers for six primes \(D\).}
\label{tab:examples}
\centering
\begin{tabular}{|r|r|r|r|r|r|}
\hline
\(D\)&\(h(-D)\)&\(\mo(D)\)&\(\me(D)\)&\(\noo(D)\)&\(\nee(D)\)\\
\hline
23  &3  &1  &7  &1    &47\\
47  &5  &5  &1  &49   &2\\
71  &7  &1  &5  &3    &74\\
167 &11 &1  &5  &7    &174\\
311 &19 &1  &11 &13   &1568\\
359 &19 &13 &1  &2528 &15\\
\hline
\end{tabular}
\end{table}

Finally, take \(D=95=5\cdot19\). Substituting \(C_{95}(X)\)
into~\eqref{eq:algorithm} and~\eqref{eq:evenratio} gives
\[
 F_{95}+E(q)=\frac{t^{12}+t^8+1}{t^{17}+t^{12}+t^9+t^8+t^5+1}.
\]
The degree difference \(r=5\) equals the least prime divisor of
\(95\). The eta quotient gives \(t^{-1}\equiv q+q^5+q^9+q^{13}
\pmod{q^{14}}\). Substitution yields
\[
 F_{95}+E(q)\equiv q^5+q^{10}+q^{13},\qquad
 E(q^5)\equiv q^5+q^{10}\pmod{q^{14}}.
\]
The terms of degrees \(5\) and \(10\) cancel, while \(E(q^{19})\) and \(E(q^{95})\)
have orders \(19\) and \(95\). Hence \(\me(95)=13\) and
\(\nee(95)=669\). At \(m=5\), for comparison, the partition value
is \(p(99)=169\,229\,875\).

\section*{AI Declaration and Formal Verification}

In view of the author's work in
AI for math at Axiom Math,
a few words about this paper are appropriate.
The ideas behind this work emerged on a flight from London,
at 35,000 feet over the Atlantic, without Wi-Fi and hence without
access to AI tools. 
To be precise, while writing a letter of recommendation for his former
University of Virginia undergraduate advisee Catherine Cossaboom, now studying
with James Maynard at Oxford, the author found himself revisiting
her REU work with Zhou~\cite{CZ} on Hecke nilpotency and partition
parity. This led him back to the work of Lee and
Zamorzaev~\cite{LZ}, students in his 2010 REU, whose trace
identities are central to this paper. Returning to this circle
of ideas led to the solution of Newman's
Problem presented here. The mathematical ideas and original proofs presented in this paper were developed by the author without AI assistance.
AI tools provided editorial assistance.

Subsequently, this paper was formalized end-to-end in Lean
by AxiomProver, the automated theorem-proving system developed
by Axiom Math. 
The formalization is end-to-end, consisting of all the proofs of the
requisite mathematical ingredients, with no additional
mathematical assumptions.
To be clear,  these include the requisite theory
of complex multiplication, cyclic isogenies and reduction in
characteristic two, the modular and Jacobi form identities,
the trace identities of Lee and Zamorzaev~\cite{LZ},
the Lambert series identities, and the nonvanishing arguments.
The formalization also includes certified algorithms for
computing Hilbert class polynomials, determining the least
admissible multipliers of prescribed parity, constructing
the two infinite sequences that solve Newman's Problem,
and verifying the computational examples in this paper.
The complete Lean source code is available at
\begin{center}
\url{https://github.com/AxiomMath/NewmanParity}.
\end{center}


\begin{thebibliography}{99}

\bibitem{Andrews}
G.~E. Andrews, \emph{The Theory of Partitions},
Encyclopedia of Mathematics and its Applications, vol.~2,
Addison-Wesley, Reading, MA, 1976. Reprinted in Cambridge Mathematical
Library, Cambridge University Press, Cambridge, 1998.

\bibitem{Cesnavicius}
K.~\v{C}esnavi\v{c}ius,
\artlink{10.2140/ant.2017.11.2001}{A modular description of \(\mathcal X_0(n)\)},
Algebra Number Theory \textbf{11} (2017), no.~9, 2001--2089.

\bibitem{CZ}
C.~Cossaboom and S.~Zhou,
\artlink{10.1007/s11139-023-00720-6}{Hecke nilpotency for modular forms mod 2 and an application to partition numbers},
Ramanujan J. \textbf{62} (2023), no.~3, 899--923.
See also \href{https://arxiv.org/pdf/2207.14768\#page=4}{arXiv:2207.14768, p.~4}.

\bibitem{Cox}
D.~A. Cox,
\artlink{10.1002/9781118400722}{Primes of the Form \(x^2+ny^2\): Fermat, Class Field Theory, and Complex Multiplication},
second ed., Pure and Applied Mathematics, John Wiley \& Sons,
Hoboken, NJ, 2013.

\bibitem{Elkies}
N.~D. Elkies,
\artlink{10.1090/amsip/007/03}{Elliptic and modular curves over finite fields and related computational issues},
in \emph{Computational Perspectives on Number Theory}
(D.~A. Buell and J.~T. Teitelbaum, eds.), AMS/IP Stud. Adv. Math.,
vol.~7, Amer. Math. Soc., Providence, RI, 1998, 21--76.

\bibitem{Eriksson}
N.~Eriksson,
\artlink{10.1155/S0161171299220558}{\(q\)-series, elliptic curves, and odd values of the partition function},
Internat. J. Math. Math. Sci. \textbf{22} (1999), no.~1, 55--65.

\bibitem{Katz}
N.~M. Katz,
\artlink{10.1007/BFb0090648}{Serre--Tate local moduli},
in \emph{Surfaces alg\'ebriques} (Orsay, 1976--78),
Lecture Notes in Math., vol.~868, Springer, Berlin, 1981, 138--202.

\bibitem{Kolberg}
O.~Kolberg,
\artlink{10.7146/math.scand.a-10584}{Note on the parity of the partition function},
Math. Scand. \textbf{7} (1959), 377--378.

\bibitem{LZ}
P.-H. Lee and A.~Zamorzaev,
\artlink{10.1142/S1793042112500236}{Parity of the partition function and traces of singular moduli},
Int. J. Number Theory \textbf{8} (2012), no.~2, 395--409.
\href{https://web.archive.org/web/20190204042925id_/http://www.mathcs.emory.edu:80/~ono/REUs/archive/results/REU2010PHLAZ.pdf}{Authors' manuscript}.

\bibitem{Maier}
R.~S. Maier,
\href{https://arxiv.org/abs/math/0611041}{\textit{On rationally parametrized modular equations}},
J. Ramanujan Math. Soc. \textbf{24} (2009), no.~1, 1--73.

\bibitem{Newman60}
M.~Newman,
\artlink{10.1090/S0002-9947-1960-0115981-2}{Periodicity modulo \(m\) and divisibility properties of the partition function},
Trans. Amer. Math. Soc. \textbf{97} (1960), no.~2, 225--236.

\bibitem{Newman61}
M.~Newman, Problem 4944, in \artlink{10.2307/2311378}{Problems for Solution: 4941--4946},
Amer. Math. Monthly \textbf{68} (1961), no.~1, 66--67, at 67.
\href{https://archive.org/details/sim_american-mathematical-monthly_1961-01_68_1/page/n72/mode/1up}{Facsimile of p.~67}.

\bibitem{OnoAP}
K.~Ono,
\artlink{10.1515/crll.1996.472.1}{Parity of the partition function in arithmetic progressions},
J. Reine Angew. Math. \textbf{472} (1996), 1--16.

\bibitem{OnoOdd}
K.~Ono,
\artlink{10.1016/S0012-365X(96)00117-3}{Odd values of the partition function},
Discrete Math. \textbf{169} (1997), nos.~1--3, 263--268.

\bibitem{OnoWeb}
K.~Ono,
\artlink{10.1090/cbms/102}{The Web of Modularity: Arithmetic of the Coefficients of Modular Forms and \(q\)-series},
CBMS Regional Conf. Ser. in Math., vol.~102, Amer. Math. Soc.,
Providence, RI, 2004.

\bibitem{OnoParity}
K.~Ono,
\artlink{10.1016/j.aim.2010.02.023}{Parity of the partition function},
Adv. Math. \textbf{225} (2010), no.~1, 349--366.

\bibitem{OS}
K.~Ono and A.~Swaminathan,
\href{https://arxiv.org/abs/2509.09553v4}{\textit{Parity of the partition function in quadratic progressions}},
with an appendix by Q.-Y. Zheng, arXiv:2509.09553v4 [math.NT] (2026).

\bibitem{ParkinShanks}
T.~R. Parkin and D.~Shanks,
\artlink{10.1090/S0025-5718-1967-0227126-9}{On the distribution of parity in the partition function},
Math. Comp. \textbf{21} (1967), no.~99, 466--480.

\bibitem{Radu}
C.-S. Radu,
\artlink{10.1515/CRELLE.2011.165}{A proof of Subbarao's conjecture},
J. Reine Angew. Math. \textbf{672} (2012), 161--175.

\bibitem{Ramanujan1919}
S.~Ramanujan,
\href{https://ramanujan.sirinudi.org/Volumes/published/ram25.html}{\textit{Some properties of \(p(n)\), the number of partitions of \(n\)}},
Proc. Cambridge Philos. Soc. \textbf{19} (1919), 207--210.

\bibitem{Ramanujan1921}
S.~Ramanujan,
\artlink{10.1007/BF01378341}{Congruence properties of partitions},
Math. Z. \textbf{9} (1921), 147--153.

\bibitem{Sutherland}
A.~V. Sutherland,
\artlink{10.1090/S0025-5718-2010-02373-7}{Computing Hilbert class polynomials with the Chinese remainder theorem},
Math. Comp. \textbf{80} (2011), no.~273, 501--538.

\bibitem{Wang}
L.~Wang,
\href{https://arxiv.org/abs/2611.10899v2}{\textit{New lower bounds for even and odd values of the partition function}},
arXiv:2611.10899v2 [math.NT] (2026).

\bibitem{Zagier}
D.~Zagier,
\href{https://people.mpim-bonn.mpg.de/zagier/files/tex/TracesSingModuli/fulltext.pdf}{\textit{Traces of singular moduli}},
in \emph{Motives, Polylogarithms and Hodge Theory, Part~I}
(F.~Bogomolov and L.~Katzarkov, eds.), Int. Press Lect. Ser.,
vol.~3, International Press, Somerville, MA, 2002, 211--244.

\end{thebibliography}
\end{document}